\documentclass[a4paper,reqno,11pt]{amsart}
\usepackage{mathrsfs}
\usepackage[all]{xy}
\usepackage{txfonts}
\usepackage{amsfonts}
\usepackage{amssymb}
\usepackage{amsfonts,amsmath,amsthm,amssymb,stmaryrd,color}
\usepackage[numbers,sort&compress]{natbib}
\usepackage{hyperref}

\newtheorem{Theorem}{Theorem}[section]
\newtheorem{Lemma}{Lemma}[section]
\newtheorem{Proposition}{Proposition}[section]
\newtheorem{Remark}{Remark}[section]

\numberwithin{equation}{section}
\usepackage[left=1 in, right=1 in,top=1 in, bottom=1 in]{geometry}

\def\XXint#1#2#3{{\setbox0=\hbox{$#1{#2#3}{\int}$ }
\vcenter{\hbox{$#2#3$ }}\kern-.6\wd0}}

\DeclareMathOperator{\diver}{div}

\def\r3{\mathbb{R}^3}
\newcommand{\na}{\nabla}

\makeatletter
\@namedef{subjclassname@2020}{\textup{2020} Mathematics Subject Classification}
\makeatother

\allowdisplaybreaks

\begin{document}

\title[ 3D incompressible non-isothermal  viscoelastic system ]{\bf G\MakeLowercase{lobal solutions of the 3}D \MakeLowercase{ incompressible non-isothermal viscoelastic system}}
\author{Chengfei Ai}
\address{Chengfei Ai \newline School of Mathematics and Statistics, Yunnan University,  Kunming, Yunnan 650091, China.}
\email{aicf5206@163.com}

\author{Yong Wang$^\ast$}
\address{Yong Wang \newline School of Mathematical Sciences, Key Laboratory of Mathematical Foundation and Computation in Nonlinear Sciences of Guangdong Higher Education Institutes, South China Normal University, Guangzhou, Guangdong 510631, China}
\email{wangyongxmu@163.com}

\thanks{$^\ast$Corresponding author: Yong Wang (wangyongxmu@163.com)}

\begin{abstract}
In this paper, we study the global existence of strong solutions for the incompressible non-isothermal viscoelastic system without any additional structural assumptions on the whole space $\mathbb{R}^{3}$. Specifically, we do not impose the ``initial state" assumption and the ``div-curl" structure for the incompressible non-isothermal viscoelastic system. Instead, by introducing an effective flux to reformulate the original system into a suitable dissipative system, and combining with a series of elegant energy estimates with appropriate time weights, then we prove the global existence of strong solutions for the incompressible non-isothermal viscoelastic system in appropriate Sobolev spaces.
\end{abstract}


\maketitle

\section{Introduction}
Viscoelastic fluids are the most important non-Newtonian fluids, which are usually described by coupling incompressible (compressible) Navier-Stokes equations and appropriate constitutive relations, as investigated by (see e.g., \cite{Joseph1990,Renardy2000}). Flows of Viscoelastic fluids, such as suspensions, polymer solutions and biofluids, are widely found in chemical production, biomedicine and other fields, and exhibit markedly different dynamical behaviour from  Newtonian fluids. Owing to the complex constitutive relations and widespread applications of viscoelastic fluid equations, numerous remarkable findings have been achieved in numerical analysis and mathematical theoretical research (see e.g., \cite{Chen-Zhang2006,Fang-Zhang-Zi2018,Forster2013,Hu-Lin-Liu2018,Hu-Wang2010,Lin-Liu-Zhang2005,Lin-Zhang2008,Joseph1990,Larson1999,Renardy2000}). In this paper, we focus on the analysis of the incompressible non-isothermal viscoelastic system, which is derived by using an energetic variational approach as done in \cite{Wang2026}.

More precisely, let us focus upon the Cauchy problem of the incompressible non-isothermal viscoelastic system in $\mathbb{R}^3$:
\begin{align}\label{1.1}
\begin{cases}
u_t+u\cdot\na u+\nabla p=\mu\Delta u+c^2\diver(\mathbb{F}\mathbb{F}^{\top}),\\
c_v(\tilde{\theta}_t+u\cdot\na\tilde{\theta})=2\mu\mathbb{D}(u):\mathbb{D}(u)+\kappa\Delta\tilde{\theta},\\
\mathbb{F}_t+u\cdot \na\mathbb{F}=\na u\mathbb{F},\\
\diver u=0, \qquad\quad (x,t)\in \mathbb{R}^3\times\mathbb{R}^+,
\end{cases}
\end{align}
with initial condition
\begin{equation}\label{1.1'}
(u,\mathbb{F},\tilde{\theta})(x,t)\mid_{t=0}=(u_{0}(x),\mathbb{F}_{0}(x), \tilde{\theta}_{0}(x)),
\end{equation}
and the far-field behaviors
\begin{equation}\label{1.2'}
(u,\mathbb{F},\tilde{\theta})(x,t)\to (0,\mathbb{I},1)\quad \mbox{as}\quad |x|\to\infty,
\end{equation}
where the unknown variables $u=u(x,t)$, $\mathbb{F}=\mathbb{F}(x,t)$, $\tilde{\theta}=\tilde{\theta}(x,t)$ denote the velocity, the deformation gradient, and the absolute temperature, respectively. The pressure $p$ is regarded as the Lagrange multiplier. $\mathbb{D}(u):=\tfrac{1}{2}(\na u+(\na u)^{\top})$ is the symmetric part of $\nabla u$. The physical parameters $\mu$, $\kappa$, $c_v$, and $c$ are all positive constants and represent the shear viscosity, the thermal conductivity, the specific heat, and the speed of elastic wave propagation, respectively.

The system (\ref{1.1}) is a complex fluid model, which combines the principles of fluid mechanics, thermodynamics, elasticity. This model can well describe the dynamic behavior of non-isothermal viscoelastic fluids. If the temperature effect in (\ref{1.1}) is neglected, the system (\ref{1.1}) is reduced to the incompressible isothermal viscoelastic system. For homogeneous incompressible, compressible and inhomogeneous incompressible cases, several important results under the structural assumptions of the isothermal viscoelastic system are obtained in \cite{Chen-Zhang2006,Fang-Han-Zhang2014,Feng-Zhu-Zi2017,Han2016,Hu-Zhao2020,Lei-Liu-Zhou2008,Lin-Liu-Zhang2005,Qian-Zhang2010,Qian2011}. In detail, the homogeneous incompressible isothermal viscoelastic system first established by Lin et al. \cite{Lin-Liu-Zhang2005}. If we take $\mathbb{E}=\mathbb{F}-\mathbb{I}$ as the perturbation for the deformation tensor $\mathbb{F}$ with respect to the identity matrix $\mathbb{I}$ as its equilibrium state. The following ``div-curl" structure was introduced in \cite{Lei-Liu-Zhou2008,Lin-Liu-Zhang2005}:
\begin{equation}\label{0.1}
\diver\mathbb{E}^{\top}=0;
\end{equation}
\begin{equation}\label{0.2}
\nabla_{k}\mathbb{E}^{ij}-\nabla_{j}\mathbb{E}^{ik}=\mathbb{E}^{lj}\nabla_{l}\mathbb{E}^{ik}-\mathbb{E}^{lk}\nabla_{l}\mathbb{E}^{ij}.
\end{equation}
Based on the above structural assumptions,  they proved the existence of global small solutions in 2 and 3 space dimensions. For compressible and inhomogeneous incompressible cases, structural assumptions similar to (\ref{0.1})-(\ref{0.2}) are formulated in \cite{Fang-Han-Zhang2014,Han2016,Hu-Wang2010,Qian-Zhang2010,Qian2011}, the authors considered the local large and global small solutions of the Cauchy problem and the initial-boundary value problem in critical Besov spaces or Sobolev spaces. More related results with regard to the isothermal viscoelastic system, see for instance \cite{Chen-Wu2018,DiIorio-Marcati-Spirito2020,Hu-Wang2010,Hu-Zhao2020,Gu-Wang-Xie2024,Huang-Yao-You2025,Hu-Meng-Zhang2025,Zhu2020,Qiu-Fang2018,
Jiang-Wu-Zhong2016} and references therein.

However, it remains unknown whether the global well-posedness of the Cauchy problem for the incompressible non-isothermal viscoelastic system \eqref{1.1} holds without the ``div-curl" structural assumptions. Significantly, by regarding the wildest ``nonlinear term" as ``linear term" through an elegant time-weighted energy framework, Zhu et al. \cite{Chen-Zhu2023,Zhu2018,Zhu2022} considered the global existence of small solutions to the homogeneous incompressible and compressible isothermal viscoelastic system without using the ``div-curl" structure in the 3D  and 2D whole space. Later, we extended the results in \cite{Chen-Zhu2023,Zhu2018,Zhu2022} to the inhomogeneous incompressible isothermal viscoelastic system by introducing a new effective tensor to transform the original system into a suitable dissipative one in \cite{Ai-Wang2025,Ai-Wang-Wu2026}. Compared with the isothermal case, the main difficulties we encounter in the non-isothermal setting are the evolution of the temperature and the dependence of the constitutive relations on the thermal state, which lead to a strongly coupled hyperbolic-parabolic system and nontrivial dissipative structure. In order to overcome these difficulties mentioned above, we need to develop a more delicate time-weighted energy framework as done in this paper.

\medskip

\textbf{Notation.} For reader's convenience, we list here the notations used throughout the manuscript. We use $a\lesssim b~(a\gtrsim b)$ if $a\leq C b~(a\geq C b)$ for some general constant $C>0$, while $a\sim b$ means that both $a\lesssim b$ and $a\gtrsim b$. Let $\nabla^{k}=\partial_{x}^{k}$ with an integer $k\geq0$ be the usual spatial derivatives of order $k$. When $s$ is negative or not an integer, $\nabla^{s}$ stands for $\Lambda^{s}$ defined by
\begin{equation*}
\nabla^{s}f=\Lambda^{s}f:=\mathscr{F}^{-1}(|\xi|^s\mathscr{F}f),
\end{equation*}
where $\mathscr{F}$ is the usual Fourier transform operator and $\mathscr{F}^{-1}$ is its inverse (see e.g., \cite{Bahouri-Chemin-Danchin2011}). We denote $\dot{H}^s(\mathbb{R}^n)$ as the homogeneous Sobolev spaces on $\mathbb{R}^n$ with the norm $\|\cdot\|_{\dot{H}^s}$ defined by $\|f\|_{\dot{H}^s}:=\|\Lambda^sf\|_{L^2}$, and $H^s(\mathbb{R}^n)$ and $L^{p}(\mathbb{R}^n)$ are the usual Sobolev and Lebesgue spaces with the norm $\|\cdot\|_{H^s}$ and the norm $\|\cdot\|_{L^{p}}$, respectively. Throughout the paper, $\left\langle u,v\right\rangle_{X}$ denotes the $X-$inner product of $u$ and $v$.

For simplicity, we do not distinguish functional spaces when scalar-valued or vector-valued functions are involved.

Now we are in a position to present the main result.

\begin{Theorem}\label{th1.1}
Assume that the initial data $(u_{0}, \mathbb{F}_{0}, \tilde{\theta}_{0})$ with $\diver u_0=0$ satisfies for some sufficiently small constant $\varepsilon>0$,
\begin{equation}\label{0.3}
\|\Lambda^{-1} u_{0}\|_{H^{3}}+\|\mathbb{F}_{0}-\mathbb{I}\|_{H^{2}}+\|\Lambda^{-1}(\tilde{\theta}_{0}-1)\|_{H^{3}}+\|\Lambda^{-1} G_{0}\|_{L^{2}}\leq\varepsilon,
\end{equation}
where $G:=\mathbb{F}\mathbb{F}^{\top}-\mathbb{I}$. Then the Cauchy problem \eqref{1.1}--\eqref{1.1'} admits a unique global solution $(u, \mathbb{F}, \tilde{\theta})(t)$ such that
\begin{align}\label{0.4}
\sup_{0\leq t\leq \infty}&\big[\|\Lambda^{-1}u(t)\|_{H^{3}}^{2}+\|(\mathbb{F}-\mathbb{I})(t)\|_{H^{2}}^{2}+\|\Lambda^{-1}(\tilde{\theta}-1)(t)\|_{H^{3}}^{2}+\|\Lambda^{-1} G(t)\|_{L^{2}}^{2}\big]\nonumber \\
&+\int_{0}^{\infty}(1+t)^{2}(\|\nabla^{2}u(t)\|_{H^{1}}^{2}+\|\nabla^{2}(\tilde{\theta}-1)(t)\|_{H^{1}}^{2})\,dt\leq\varepsilon.
\end{align}
\end{Theorem}

We give some remarks in the following.
\begin{Remark}
As pointed out in \cite{Chen-Zhu2023}, since the Sobolev inequalities are critical in the two-dimensional case, the methods in this paper cannot be directly applied to the 2D whole space case, and the new refined time-weight energy estimates need to be developed to handle it.
\end{Remark}

\begin{Remark}
In the present work, the small assumption about the initial data $\|\Lambda^{-1}u_{0}\|_{L^{2}}+\|\Lambda^{-1}(\tilde{\theta}_{0}-1)\|_{L^{2}}+\|\Lambda^{-1}G_{0}\|_{L^{2}}<\varepsilon$ in Theorem \ref{th1.1} cannot be removed. If the initial data $(u_{0}, \tilde{\theta}_{0}, \mathbb{F}_{0})$ only belong to the non-negative index Sobolev space, the existence of global classical solutions for the incompressible non-isothermal viscoelastic system \eqref{1.1} remains unknown without help of the ``div-curl" structure.
\end{Remark}

\begin{Remark}
In this paper, the effective flux $G$ is defined as $G:=\mathbb{F}\mathbb{F}^{\top}-\mathbb{I}$, and the following result can be easily derived
\begin{equation*}
\|\Lambda^{-1}G_{0}\|_{L^{2}}\lesssim\|\Lambda^{-1}(\mathbb{F}_0-\mathbb{I})\|_{H^3}^2+\|\Lambda^{-1}(\mathbb{F}_0-\mathbb{I})\|_{H^3},
\end{equation*}
which implies that (\ref{0.3}) can be derived from the following assumption
\begin{equation*}
\| \Lambda^{-1}u_{0}\|_{H^{3}}+\|\Lambda^{-1}(\mathbb{F}_{0}-\mathbb{I})\|_{H^{3}}+\|\Lambda^{-1}(\tilde{\theta}_{0}-1)\|_{H^{3}}\leq\delta
\end{equation*}
for some small $\delta>0$.
\end{Remark}

The rest of this paper is organized as follows. In Section \ref{se2}, we first make a reformulation for the original system and define various energies associated with the resulting system. In addition, we also present a useful result which is used in the following sections. Finally, we establish the estimates for the various energies. In Section \ref{se3}, By virtue of the refined energy estimates in Section \ref{se2} together with the continuous argument, we can complete the proof of Theorem \ref{th1.1}. In Appendix A, we derive the system \eqref{1.1} by using an energetic variational approaches. In Appendix B, we present some useful results which are frequently used in the previous sections.

\section{Energy Framework}\label{se2}
In this section, we first make appropriate transformations to system (\ref{1.1}). Then we give various energies and useful result that play important roles in the subsequent sections.
\subsection{Reformulation}
\ \ \ \\
Since the specific values of the positive coefficients $\mu>0, c>0, c_v>0, \kappa>0$ in (\ref{1.1}) are not essential in the present setting, so we take $\mu=c=c_v=\kappa=1$ and define $\theta:=\tilde{\theta}-1$ in the remainder of this paper.
\begin{align}\label{2.1}
\begin{cases}
u_t+u\cdot\na u+\nabla p=\Delta u+\diver(\mathbb{F}\mathbb{F}^{\top}),\\
\theta_t+u\cdot\na\theta=2\mathbb{D}(u):\mathbb{D}(u)+\Delta\theta,\\
\mathbb{F}_t+u\cdot \na\mathbb{F}=\na u\mathbb{F},\\
\diver u=0, \qquad\quad (x,t)\in \mathbb{R}^3\times\mathbb{R}^+.
\end{cases}
\end{align}
Next, we define the following quantity
\begin{equation}\label{2.2}
G:=\mathbb{F}\mathbb{F}^{\top}-\mathbb{I}.
\end{equation}
From the third equation in (\ref{2.1}), we can derive
\begin{equation}\label{2.3}
(\mathbb{F}\mathbb{F}^{\top})_{t}+u\cdot\nabla(\mathbb{F}\mathbb{F}^{\top})=\nabla u \mathbb{F}\mathbb{F}^{\top}+\mathbb{F}\mathbb{F}^{\top}(\nabla u)^{\top}.
\end{equation}
From (\ref{2.2}) and (\ref{2.3}), we can get the evolution for the quantity $G$
\begin{equation}\label{2.4}
G_{t}+u\cdot \nabla G+Q(\nabla u, G)=2\mathbb{D}(u),
\end{equation}
where $Q(\nabla u, G)=-\nabla uG-G(\nabla u)^{\top}$ and $\mathbb{D}(u)=\frac{1}{2}(\nabla u+(\nabla u)^{\top})$.

Combining (\ref{2.1}) with (\ref{2.4}), then the following new evolution system is established
\begin{equation}\label{2.5}
\begin{cases}
u_{t}-\Delta u+u\cdot\nabla u+\nabla p=\diver G,\\
\theta_t+u\cdot\na\theta=2\mathbb{D}(u):\mathbb{D}(u)+\Delta\theta,\\
G_{t}+ u\cdot\nabla G+Q(\nabla u, G)=2\mathbb{D}(u), \\
\diver u=0, \qquad\qquad (x,t)\in\mathbb{R}^{3}\times\mathbb{R}^{+}.
\end{cases}
\end{equation}
\subsection{Various refined energies}
\ \ \ \\

Based on the analysis above, for any $t>0$, we can state the following various refined energies for the new system (\ref{2.5}). We first define the following basic energy and assistant energy:
\begin{align}\label{2.6}
\mathcal{E}_{a}(t)&:=\sup_{0\leq \tau\leq t}\|(\mathbb{F}-\mathbb{I})(\tau)\|_{H^{2}}^{2},\nonumber \\
\mathcal{E}_{0}(t)&:=\sup_{0\leq \tau\leq t}(\|\Lambda^{-1}u(\tau)\|_{H^{3}}^{2}+\|\Lambda^{-1}\theta(\tau)\|_{H^{3}}^{2}+\|\Lambda^{-1}G(\tau)\|_{H^{3}}^{2})\nonumber \\
&\ \ \ \ +\int_{0}^{t}\left(\|u(\tau)\|_{H^{3}}^{2}+\|\theta(\tau)\|_{H^{3}}^{2}
+\|\Lambda^{-1}\mathbb{P}\diver G(\tau)\|_{H^{2}}^{2}\right)\,d\tau,
\end{align}
where $\mathbb{P}=\mathbb{I}+\nabla (-\Delta)^{-1}\diver $ is the Helmholtz projection operator (cf. \cite{Temam1977}).\\
Moreover, the two time-weighted energies given by
\begin{align}\label{2.7}
\mathcal{E}_{w}(t)&:=\sup_{0\leq \tau\leq t}(1+\tau)(\|u(\tau)\|_{H^{2}}^{2}+\|\theta(\tau)\|_{H^{2}}^{2}+\|\Lambda^{-1}\mathbb{P}\diver  G(\tau)\|_{H^{2}}^{2})\nonumber \\
&\ \ \ \ +\int_{0}^{t}(1+\tau)(\|\nabla u(\tau)\|_{H^{2}}^{2}+\|\nabla \theta(\tau)\|_{H^{2}}^{2}+\|\mathbb{P}\diver  G(\tau)\|_{H^{1}}^{2})\,d\tau,
\end{align}
and
\begin{align}\label{2.8}
\mathcal{E}_{s}(t)&:=\sup_{0\leq \tau\leq t}(1+\tau)^{2}(\|\nabla u(\tau)\|_{H^{1}}^{2}+\|\nabla \theta(\tau)\|_{H^{1}}^{2}+\|\mathbb{P}\diver  G(\tau)\|_{H^{1}}^{2})\nonumber \\
&\ \ \ \ +\int_{0}^{t}(1+\tau)^{2}(\|\nabla^{2} u(\tau)\|_{H^{1}}^{2}+\|\nabla^{2} \theta(\tau)\|_{H^{1}}^{2}+\|\nabla\mathbb{P}\diver  G(\tau)\|_{L^{2}}^{2})\,d\tau.
\end{align}
For the energies defined above, by using Gagliardo-Nirenberg's interpolation inequalities, we arrive at the following result
\begin{equation}\label{2.9}
\mathcal{E}_{w}(t)\leq\mathcal{E}_{0}^{\frac{1}{2}}(t)\mathcal{E}_{s}^{\frac{1}{2}}(t).
\end{equation}

Finally, the total energy $\mathcal{E}_{total}(t)$ is defined as follows
\begin{equation}\label{2.10}
\mathcal{E}_{total}(t):=\mathcal{E}_{0}(t)+\mathcal{E}_{a}(t)+\mathcal{E}_{w}(t)+\mathcal{E}_{s}(t).
\end{equation}

Next, we also recall the following useful result.

\begin{Lemma}\label{le2.1}
Assume that $[\mathbb{F}_{ij}]_{3\times3}, u$ are a some smooth tensor and  a three-dimensional vector field, respectively. Then it holds that
\begin{equation*}
\mathbb{P}\diver (u\cdot\nabla\mathbb{F})=\mathbb{P}(u\cdot\nabla\mathbb{P}\diver \mathbb{F})+\mathbb{P}(\nabla u\cdot\nabla\mathbb{F})-\mathbb{P}(\nabla u\cdot\nabla\Delta^{-1}\diver \diver \mathbb{F}),
\end{equation*}
where the $i$-th components of $\nabla u\cdot\nabla\mathbb{F}$ and $\nabla u\cdot\nabla\Delta^{-1}\diver \diver \mathbb{F}$ are written as
\begin{align*}
&[\nabla u\cdot\nabla\mathbb{F}]_{i}=\sum_{j=1}^{3}\partial_{j}u\cdot\nabla\mathbb{F}_{ij};\\
&[\nabla u\cdot\nabla\Delta^{-1}\diver \diver \mathbb{F}]_{i}=\partial_{i}u\cdot\nabla\Delta^{-1}\diver \diver \mathbb{F}.
\end{align*}
\end{Lemma}
\begin{proof}
See Proposition 3.1 in \cite{Zhu2018}.
\end{proof}

\subsection{Estimates of basic energy and assistant energy $\mathcal{E}_{0}(t), \mathcal{E}_{a}(t)$}
\ \ \ \\

The following Lemma \ref{le2.2} and Lemma \ref{le2.3} give estimates for the basic energy $\mathcal{E}_{0}(t)$ and dissipated energy $\mathcal{E}_{a}(t)$, respectively:
\begin{Lemma}\label{le2.2}
Assume that $\mathcal{E}_{a}(t)$ is defined as in (\ref{2.6}). Then the following estimate is given
\begin{equation}\label{2.11}
\mathcal{E}_{a}(t)\lesssim\mathcal{E}_{a}(0)+\mathcal{E}_{a}(t)\mathcal{E}_{total}^{\frac{1}{2}}(t)+\mathcal{E}_{a}^{\frac{1}{2}}(t)\mathcal{E}_{total}^{\frac{1}{2}}(t)
\end{equation}
for any $t>0$.
\end{Lemma}
\begin{proof}
The estimate is similar to that for $\mathbb{F}-\mathbb{I}$ in Lemma 2.5 of \cite{Ai-Wang2025}.
\end{proof}

\begin{Lemma}\label{le2.3}
Assume that $\mathcal{E}_{0}(t)$ is defined as in (\ref{2.6}). Then the following estimate is given
\begin{equation}\label{2.12}
\mathcal{E}_{0}(t)\lesssim\mathcal{E}_{0}(0)+\mathcal{E}_{total}(t)+\mathcal{E}_{total}^{\frac{3}{2}}(t)
\end{equation}
for any $t>0$.
\end{Lemma}

\begin{proof}
We divide the estimate of the basic energy $\mathcal{E}_{0}(t)$ into two steps. To achieve this, we first divide the basic energy $\mathcal{E}_{0}(t)$ into the following two parts
\begin{align*}
&\mathcal{E}_{01}(t)=\sup_{0\leq \tau\leq t}(\|\Lambda^{-1}u(\tau)\|_{H^{3}}^{2}+\|\Lambda^{-1}\theta(\tau)\|_{H^{3}}^{2}+\|\Lambda^{-1}G(\tau)\|_{H^{3}}^{2})+\int_{0}^{t}\left(\| u(\tau)\|_{H^{3}}^{2}+\|\theta(\tau)\|_{H^{3}}^{2}\right)\,d\tau, \\
&\mathcal{E}_{02}(t)=\int_{0}^{t}\|\Lambda^{-1}\mathbb{P}\diver G(\tau)\|_{H^{2}}^{2}\,d\tau.
\end{align*}
\textbf{Step 1.} The estimate of $\mathcal{E}_{01}(t)$.\\
Applying the operator $\nabla^{k}\Lambda^{-1}(k=0,...,3)$ to (\ref{2.5}). Then taking inner product of $(2\nabla^{k}\Lambda^{-1}u,\nabla^{k}\Lambda^{-1}\theta,\nabla^{k}\Lambda^{-1}G)$ for the corresponding equations in $(\ref{2.5})$, we get
\begin{align}\label{2.13}
\frac{1}{2}\frac{d}{dt}\left(2\|\Lambda^{-1}u\|_{H^{3}}^{2}+\|\Lambda^{-1}\theta\|_{H^{3}}^{2}+\|\Lambda^{-1}G\|_{H^{3}}^{2}\right)+2\|u\|_{H^{3}}^{2}+\| \theta\|_{H^{3}}^{2}=I_{1}+I_{2}+I_{3}+I_{4},
\end{align}
where
\begin{align*}
&I_{1}=\sum_{k=0}^{3}2\left(\left\langle\nabla^{k}\Lambda^{-1}\diver  G,\nabla^{k}\Lambda^{-1}u\right\rangle_{L^{2}}+\left\langle\nabla^{k}\Lambda^{-1}\mathbb{D}(u),\nabla^{k}\Lambda^{-1}G\right\rangle_{L^{2}}\right);\\
&I_{2}=-2\sum_{k=0}^{3}\left\langle\nabla^{k}\Lambda^{-1}(u\cdot\nabla u),\nabla^{k}\Lambda^{-1}u\right\rangle_{L^{2}};\\
&I_{3}=-\sum_{k=0}^{3}\left(\left\langle\nabla^{k}\Lambda^{-1}(u\cdot\nabla \theta),\nabla^{k}\Lambda^{-1}\theta\right\rangle_{L^{2}}+\left\langle\nabla^{k}\Lambda^{-1}(u\cdot\nabla G),\nabla^{k}\Lambda^{-1}G\right\rangle_{L^{2}}\right);\\
&I_{4}=\sum_{k=0}^{3}\left(2\left\langle\nabla^{k}\Lambda^{-1}(|\mathbb{D}(u)|^{2}),\nabla^{k}\Lambda^{-1}\theta\right\rangle_{L^{2}}-\left\langle\nabla^{k}\Lambda^{-1}Q(\nabla u, G),\nabla^{k}\Lambda^{-1}G\right\rangle_{L^{2}}\right).
\end{align*}
For $I_{1}$, using integration by parts together with the symmetry $G_{ij}=G_{ji}$, we obtain
\begin{align}\label{2.14}
I_{1}&=\sum_{k=0}^{3}\int_{\mathbb{R}^{3}}2\bigg(\nabla^{k}\Lambda^{-1}\diver  G\nabla^{k}\Lambda^{-1}u+\sum_{i,j=1}^{3}\nabla^{k}\Lambda^{-1}\frac{\partial_{j}u_{i}+\partial_{i}u_{j}}{2}\nabla^{k}\Lambda^{-1}G_{ij}\bigg)\,dx\nonumber \\
&=\sum_{k=0}^{3}2\int_{\mathbb{R}^{3}}\bigg(\nabla^{k}\Lambda^{-1}\diver  G\nabla^{k}\Lambda^{-1}u-\sum_{i,j=1}^{3}\frac{\nabla^{k}\Lambda^{-1}u_{i}\nabla^{k}\Lambda^{-1}\partial_{j}G_{ij}+\nabla^{k}\Lambda^{-1}u_{j}\nabla^{k}\Lambda^{-1}\partial_{i}G_{ij}}{2}\bigg)\,dx\nonumber \\
&=\sum_{k=0}^{3}2\int_{\mathbb{R}^{3}}\bigg(\nabla^{k}\Lambda^{-1}\diver  G\nabla^{k}\Lambda^{-1}u-\sum_{i,j=1}^{3}\nabla^{k}\Lambda^{-1}u_{i}\nabla^{k}\Lambda^{-1}\partial_{j}G_{ij}\bigg)\,dx\nonumber \\
&=0.
\end{align}
For $I_{2}$, making use of the divergence-free condition, H\"{o}lder's inequality and Sobolev's imbedding theorem, we have
\begin{align}\label{2.15}
I_{2}&\leq C\|u\otimes u\|_{H^{3}}\|\Lambda^{-1} u\|_{H^{3}}\leq C\|u\|_{H^{3}}\|u\|_{L^{\infty}}\|\Lambda^{-1} u\|_{H^{3}}\leq C\|u\|_{H^{3}}^{2}\|\Lambda^{-1} u\|_{H^{3}}.
\end{align}
Integrating (\ref{2.15}) with respect to time yields
\begin{align}\label{2.16}
\int_{0}^{t}|I_{2}(\tau)|\,d\tau&\lesssim\sup_{0\leq \tau\leq t}\|\Lambda^{-1} u(\tau)\|_{H^{3}}\int_{0}^{t}\|u\|_{H^{3}}^{2}\,d\tau\nonumber \\
&\lesssim\mathcal{E}_{0}^{\frac{3}{2}}(t).
\end{align}
For $I_{3}$, it follows from Lemma \ref{le5.1}, H\"{o}lder's inequality and the divergence free condition that
\begin{align}\label{2.17}
I_{3}&\lesssim\|\theta u\|_{L^{2}}\|\Lambda^{-1}\theta\|_{L^{2}}+\left\langle\nabla (u\cdot\nabla\theta),\nabla\theta\right\rangle_{L^{2}}+\left\langle\nabla^{2} (u\cdot\nabla\theta),\nabla^{2}\theta\right\rangle_{L^{2}}+\|u\otimes G\|_{L^{2}}\|\Lambda^{-1}G\|_{L^{2}}\nonumber \\
&\ \ \ \ +\left\langle\nabla (u\cdot\nabla G),\nabla G\right\rangle_{L^{2}}+\left\langle\nabla^{2} (u\cdot\nabla G),\nabla^{2}G\right\rangle_{L^{2}}\nonumber \\
&\lesssim\|u\|_{L^{\infty}}\|\theta\|_{L^{2}}\|\Lambda^{-1}\theta\|_{L^{2}}+\|\nabla u\|_{L^{\infty}}\|\nabla\theta\|_{H^{1}}^{2}+\|\nabla^{2} u\|_{L^{6}}\|\nabla\theta\|_{L^{3}}\|\nabla^{2}\theta\|_{L^{2}}+\|u\|_{L^{\infty}}\|G\|_{L^{2}}\|\Lambda^{-1}G\|_{L^{2}}\nonumber \\
&\ \ \ \ +\|\nabla u\|_{L^{\infty}}\|\nabla G\|_{H^{1}}^{2}+\|\nabla^{2} u\|_{L^{6}}\|\nabla G\|_{L^{3}}\|\nabla^{2}G\|_{L^{2}}\nonumber \\
&\lesssim\Big(\|\nabla u\|_{L^{2}}^{\frac{1}{2}}\|\nabla^{2} u\|_{L^{2}}^{\frac{1}{2}}+\|\nabla u\|_{L^{2}}^{\frac{1}{4}}\|\nabla^{3} u\|_{L^{2}}^{\frac{3}{4}}+\|\nabla^{3} u\|_{L^{2}}\Big)\Big(\|\Lambda^{-1}\theta\|_{H^{3}}^{2}+\|\Lambda^{-1}G\|_{H^{3}}^{2}\Big).
\end{align}
Integrating (\ref{2.17}) from $0$ to $t$, we have
\begin{align}\label{2.18}
\int_{0}^{t}|I_{3}(\tau)|\,d\tau&\lesssim\sup_{0\leq \tau\leq t}(\|\Lambda^{-1}\theta\|_{H^{3}}^{2}+\|\Lambda^{-1}G\|_{H^{3}}^{2})\Big[\int_{0}^{t}(1+\tau)^{-\frac{3}{4}}(1+\tau)^{\frac{1}{4}}\|\nabla u\|_{L^{2}}^{\frac{1}{2}}(1+\tau)^{\frac{1}{2}}\|\nabla^{2} u\|_{L^{2}}^{\frac{1}{2}}\,d\tau\nonumber \\
&\ \ \ \ +\int_{0}^{t}(1+\tau)^{-\frac{7}{8}}(1+\tau)^{\frac{1}{8}}\|\nabla u\|_{L^{2}}^{\frac{1}{4}}(1+\tau)^{\frac{3}{4}}\|\nabla^{3} u\|_{L^{2}}^{\frac{3}{4}}\,d\tau+\int_{0}^{t}\|\nabla^{3} u\|_{L^{2}}\,d\tau\Big]\nonumber \\
&\lesssim\mathcal{E}_{0}(t)\Big(\mathcal{E}_{w}^{\frac{1}{4}}(t)\mathcal{E}_{s}^{\frac{1}{4}}(t)+\mathcal{E}_{w}^{\frac{1}{8}}(t)\mathcal{E}_{s}^{\frac{3}{8}}(t)
+\mathcal{E}_{s}^{\frac{1}{2}}(t)\Big)\nonumber \\
&\lesssim\mathcal{E}_{0}(t)\Big(\mathcal{E}_{w}^{\frac{1}{2}}(t)+\mathcal{E}_{s}^{\frac{1}{2}}(t)\Big)\nonumber \\
&\lesssim\mathcal{E}_{0}(t)\Big(\mathcal{E}_{0}^{\frac{1}{4}}(t)\mathcal{E}_{s}^{\frac{1}{4}}(t)+\mathcal{E}_{s}^{\frac{1}{2}}(t)\Big)\lesssim\mathcal{E}_{0}^{\frac{3}{2}}(t)
+\mathcal{E}_{s}^{\frac{3}{2}}(t).
\end{align}
For $I_{4}$, utilizing integration by parts, Sobolev's imbedding theorem, H\"{o}lder's inequality and Lemma \ref{le5.3}, we have
\begin{align}\label{2.19}
I_{4}&\lesssim\|\Lambda^{-1}(|\mathbb{D}(u)|^{2})\|_{L^{2}}\|\Lambda^{-1}\theta\|_{L^{2}}+\|\Lambda^{-1}Q\|_{L^{2}}\|\Lambda^{-1}G\|_{L^{2}}+\sum_{k=0}^{2}\left\langle\nabla^{k} (|\mathbb{D}(u)|^{2}),\nabla^{k}\theta\right\rangle_{L^{2}}\nonumber \\
&\ \ \ \ +\sum_{k=0}^{2}\left\langle\nabla^{k} Q,\nabla^{k}G\right\rangle_{L^{2}}\nonumber \\
&\lesssim\||\mathbb{D}(u)|^{2}\|_{L^{\frac{6}{5}}}\|\Lambda^{-1}\theta\|_{L^{2}}+\|Q\|_{L^{\frac{6}{5}}}\|\Lambda^{-1}G\|_{L^{2}}+(\|\nabla u\|_{L^{\infty}}\|\nabla u\|_{L^{2}}+\|\nabla u\|_{L^{\infty}}\|\nabla^{2} u\|_{H^{1}})\|\theta\|_{H^{2}}\nonumber \\
&\ \ \ \ +(\|\nabla u\|_{L^{\infty}}\|G\|_{H^{2}}+\|\nabla^{2} u\|_{L^{4}}\|G\|_{W^{1,4}}+\|\nabla^{3} u\|_{L^{2}}\|G\|_{L^{\infty}})\|G\|_{H^{2}}\nonumber \\
&\lesssim\|\nabla u\|_{L^{3}}\|\nabla u\|_{L^{2}}\|\Lambda^{-1}\theta\|_{L^{2}}+\|\nabla u\|_{L^{3}}\|G\|_{L^{2}}\|\Lambda^{-1}G\|_{L^{2}}+\|\nabla^{2} u\|_{H^{1}}\|\nabla u\|_{L^{2}}\|\theta\|_{H^{2}}\nonumber \\
&\ \ \ \ +\|\nabla^{2} u\|_{H^{1}}^{2}\|\theta\|_{H^{2}}+\|\nabla^{2} u\|_{H^{1}}\|G\|_{H^{2}}^{2}\nonumber \\
&\lesssim\|\nabla u\|_{H^{1}}^{2}\|\Lambda^{-1}\theta\|_{H^{3}}+\Big(\|\nabla u\|_{L^{2}}^{\frac{1}{2}}\|\nabla^{2} u\|_{L^{2}}^{\frac{1}{2}}+\|\nabla^{2} u\|_{H^{1}}\Big)\|\Lambda^{-1}G\|_{H^{3}}^{2}.
\end{align}
Integrating (\ref{2.19}) from $0$ to $t$, we have
\begin{align}\label{2.20}
\int_{0}^{t}|I_{4}(\tau)|\,d\tau&\lesssim\mathcal{E}_{0}^{\frac{3}{2}}(t)+\mathcal{E}_{s}^{\frac{3}{2}}(t).
\end{align}
Finally, integrating (\ref{2.13}) with time, and combining (\ref{2.14}), (\ref{2.16}), (\ref{2.18}) with (\ref{2.20}),  we get
\begin{align}\label{2.21}
\mathcal{E}_{01}(t)&\lesssim\|\Lambda^{-1}(u_{0},\theta_{0},G_{0})\|_{H^{3}}^{2}+\mathcal{E}_{0}^{\frac{3}{2}}(t)+\mathcal{E}_{s}^{\frac{3}{2}}(t)\nonumber \\
&\lesssim\mathcal{E}_{0}(0)+\mathcal{E}_{total}^{\frac{3}{2}}(t).
\end{align}

\textbf{Step 2.} The estimate of $\mathcal{E}_{02}(t)$.\\
Applying operator $\mathbb{P}$ on the first equation of system (\ref{2.5}), we have
\begin{equation}\label{2.22}
u_{t}-\Delta u+\mathbb{P}(u\cdot\nabla u)=\mathbb{P}(\diver  G).
\end{equation}
Applying $\nabla^{k}\Lambda^{-1}(k=0,1,2)$ to (\ref{2.22}), and taking inner product with $\nabla^{k}\Lambda^{-1}\mathbb{P}(\diver  G)$, we have
\begin{equation}\label{2.23}
\|\Lambda^{-1}\mathbb{P}(\diver  G)\|_{H^{2}}^{2}=I_{5}+I_{6}+I_{7},
\end{equation}
where
\begin{align*}
&I_{5}=-\sum_{k=0}^{2}\left\langle\nabla^{k}\Lambda^{-1}\Delta u,\nabla^{k}\Lambda^{-1}\mathbb{P}(\diver  G)\right\rangle_{L^{2}};\\
&I_{6}=\sum_{k=0}^{2}\left\langle\nabla^{k}\Lambda^{-1}\mathbb{P}(u\cdot\nabla u),\nabla^{k}\Lambda^{-1}\mathbb{P}(\diver  G)\right\rangle_{L^{2}};\\
&I_{7}=\sum_{k=0}^{2}\left\langle\nabla^{k}\Lambda^{-1} u_{t},\nabla^{k}\Lambda^{-1}\mathbb{P}(\diver  G)\right\rangle_{L^{2}}.
\end{align*}
For $I_{5}$, using H\"{o}lder's and Young's inequalities, we have
\begin{align}\label{2.24}
I_{5}\leq C\|\nabla u\|_{H^{2}}\|\Lambda^{-1}\mathbb{P}(\diver  G)\|_{H^{2}}\leq C_{\eta}\|\nabla u\|_{H^{2}}^{2}+\eta\|\Lambda^{-1}\mathbb{P}(\diver  G)\|_{H^{2}}^{2},
\end{align}
where $\eta$ is a sufficiently small positive constant.\\
Integrating (\ref{2.24}) from $0$ to $t$, one gets
\begin{align}\label{2.25}
\int_{0}^{t}|I_{5}(\tau)|\,d\tau&\leq C_{\eta}\int_{0}^{t}\|\nabla u\|_{H^{2}}^{2}\,d\tau+\eta\int_{0}^{t}\|\Lambda^{-1}\mathbb{P}(\diver  G)\|_{H^{2}}^{2}\,d\tau\nonumber \\
&\leq C_{\eta}\mathcal{E}_{01}(t)+\eta\mathcal{E}_{02}(t).
\end{align}
For the estimates of $I_{6}$ and $I_{7}$, it is similar to the proof in the second part of Lemma 3.2 in \cite{Zhu2018}, we get
\begin{align}\label{2.26}
\int_{0}^{t}|I_{6}(\tau)|\,d\tau&\lesssim\mathcal{E}_{0}^{\frac{3}{2}}(t);\nonumber \\
\int_{0}^{t}|I_{7}(\tau)|\,d\tau&\lesssim\mathcal{E}_{01}(t)+\mathcal{E}_{0}^{\frac{3}{2}}(t)+\mathcal{E}_{s}^{\frac{3}{2}}(t).
\end{align}
Integrating (\ref{2.23}) from $0$ to $t$, and combining (\ref{2.25}) with (\ref{2.26}), it holds that
\begin{align}\label{2.27}
\mathcal{E}_{02}(t)&=\int_{0}^{t}\|\Lambda^{-1}\mathbb{P}\diver G(\tau)\|_{H^{2}}^{2}\,d\tau\nonumber \\
&\lesssim\mathcal{E}_{01}(t)+\mathcal{E}_{02}(t)+\mathcal{E}_{0}^{\frac{3}{2}}(t)+\mathcal{E}_{s}^{\frac{3}{2}}(t).
\end{align}
From the estimates of (\ref{2.21}) and (\ref{2.27}), we finally derive that
\begin{align}\label{2.28}
\mathcal{E}_{0}(t)\lesssim\mathcal{E}_{0}(0)+\mathcal{E}_{total}(t)+\mathcal{E}_{total}^{\frac{3}{2}}(t).
\end{align}
Therefore, the proof of Lemma \ref{le2.3} is completed.

\end{proof}

\subsection{Estimates of the strongly dissipative time-weighted energy $\mathcal{E}_{s}(t)$}
\ \ \ \\
In this subsection, our main aim is to establish that the estimate of the strongly dissipative time-weighted energy $\mathcal{E}_{s}(t)$.
\begin{Lemma}\label{le2.4}
Assume that $\mathcal{E}_{s}(t)$ is defined as in (\ref{2.8}). Then the following estimate is given
\begin{equation}\label{2.29}
\mathcal{E}_{s}(t)\lesssim\mathcal{E}_{s}(0)+\mathcal{E}_{total}(t)+\mathcal{E}_{total}^{\frac{3}{2}}(t)
\end{equation}
for any $t>0$.
\end{Lemma}
\begin{proof}
Adopting the proof strategy from Lemma \ref{le2.3}, we still divide the strongly dissipative time-weighted energy $\mathcal{E}_{s}(t)$ into the following two parts:
\begin{align*}
&\mathcal{E}_{s1}(t):=\sup_{0\leq \tau\leq t}(1+\tau)^{2}(\|\nabla u(\tau)\|_{H^{1}}^{2}+\|\nabla \theta(\tau)\|_{H^{1}}^{2}+\|\mathbb{P}\diver  G(\tau)\|_{H^{1}}^{2})\nonumber \\
&\ \ \ \ \ \ \ \ \ \ \ \ \ \ +\int_{0}^{t}(1+\tau)^{2}(\|\nabla^{2} u(\tau)\|_{H^{1}}^{2}+\|\nabla^{2} \theta(\tau)\|_{H^{1}}^{2})\,d\tau, \\
&\mathcal{E}_{s2}(t):=\int_{0}^{t}(1+\tau)^{2}\|\nabla\mathbb{P}\diver  G(\tau)\|_{L^{2}}^{2}\,d\tau.
\end{align*}
\textbf{Step 1.} The estimate of $\mathcal{E}_{s1}(t)$.\\
Applying the operators $\nabla^{1+k}, \nabla^{1+k}, \nabla^{k}\mathbb{P}{\rm div}, (k=0,1)$ to $(\ref{2.5})_{1}, (\ref{2.5})_{2}$ and $(\ref{2.5})_{3}$, respectively, one gets
\begin{equation}\label{2.30}
\begin{cases}
\nabla^{k+1}u_{t}-\nabla^{k+1}\Delta u+\nabla^{k+1}(u\cdot\nabla u)+\nabla^{k+1}\nabla p=\nabla^{k+1}\diver  G,\\
\nabla^{k+1}\theta_{t}-\nabla^{k+1}\Delta \theta+\nabla^{k+1}(u\cdot\nabla \theta)=2\nabla^{k+1}(|\mathbb{D}(u)|^{2}) ,\\
\nabla^{k}\mathbb{P}\diver  G_{t}+\nabla^{k}\mathbb{P}\diver (u\cdot\nabla G)+\nabla^{k}\mathbb{P}\diver  Q(\nabla u, G)=\nabla^{k}\Delta u.
\end{cases}
\end{equation}
Then taking inner product with $(\nabla^{1+k}u,\nabla^{1+k}\theta,\nabla^{k}\mathbb{P}\diver G)$ for $(\ref{2.30})_{1}, (\ref{2.30})_{2}$ and $(\ref{2.30})_{3}$, respectively. Multiplying the resulting equations by the time weight $(1+t)^{2}$, we obtain
\begin{align}\label{2.31}
&\frac{1}{2}\frac{d}{dt}\left[(1+t)^{2}(\|\nabla u(t)\|_{H^{1}}^{2}+\|\nabla \theta(t)\|_{H^{1}}^{2}+\|\mathbb{P}\diver  G(t)\|_{H^{1}}^{2})\right]\nonumber \\
&+(1+t)^{2}(\|\nabla^{2} u(t)\|_{H^{1}}^{2}+\|\nabla^{2} \theta(t)\|_{H^{1}}^{2})
=J_{1}+J_{2}+J_{3}+J_{4}+J_{5},
\end{align}
where
\begin{align*}
&J_{1}=(1+t)(\|\nabla u(t)\|_{H^{1}}^{2}+\|\nabla \theta(t)\|_{H^{1}}^{2}+\|\mathbb{P}\diver  G(t)\|_{H^{1}}^{2});\\
&J_{2}=(1+t)^{2}\sum_{k=0}^{1}\left(\left\langle\nabla^{k+1}\diver  G,\nabla^{k+1}u\right\rangle_{L^{2}}+\left\langle\nabla^{k}\Delta u,\nabla^{k}\mathbb{P}\diver  G\right\rangle_{L^{2}}\right);\\
&J_{3}=-(1+t)^{2}\sum_{k=0}^{1}\left(\left\langle\nabla^{k+1}(u\cdot\nabla u),\nabla^{k+1}u\right\rangle_{L^{2}}+\left\langle\nabla^{k+1}(u\cdot\nabla \theta),\nabla^{k+1}\theta\right\rangle_{L^{2}}\right);\\
&J_{4}=-(1+t)^{2}\sum_{k=0}^{1}\left\langle\nabla^{k}\mathbb{P}\diver (u\cdot\nabla G),\nabla^{k}\mathbb{P}\diver  G\right\rangle_{L^{2}};\\
&J_{5}=2(1+t)^{2}\sum_{k=0}^{1}\left(\left\langle\nabla^{k+1}(|\mathbb{D}(u)|^{2}),\nabla^{k+1}\theta\right\rangle_{L^{2}}-\left\langle\nabla^{k}\mathbb{P}\diver  Q(\nabla u, G),\nabla^{k}\mathbb{P}\diver  G\right\rangle_{L^{2}}\right).
\end{align*}
For $J_{1}$, we can directly conclude that
\begin{align}\label{2.32}
\int_{0}^{t}|J_{1}(\tau)|\,d\tau&\lesssim\int_{0}^{t}(1+\tau)(\|\nabla u(\tau)\|_{H^{1}}^{2}+\|\nabla \theta(\tau)\|_{H^{1}}^{2}+\|\mathbb{P}\diver  G(\tau)\|_{H^{1}}^{2})\,d\tau\nonumber \\
&\lesssim\mathcal{E}_{w}(t)\lesssim\mathcal{E}_{0}^{\frac{1}{2}}(t)\mathcal{E}_{s}^{\frac{1}{2}}(t).
\end{align}
For $J_{2}$, similar to (\ref{2.14}), applying integration by parts and divergence free condition $\diver u=0$, we have
\begin{equation}\label{2.33}
J_{2}=0.
\end{equation}
For $J_{3}$, using integration by parts,  H\"{o}lder's inequality, Young's inequality and Sobolev's imbedding theorem, one gets
\begin{align}\label{2.34}
J_{3}&\lesssim(1+t)^{2}(\|u\cdot\nabla u\|_{H^{1}}\|\nabla^{2} u\|_{H^{1}}+\|u\cdot\nabla \theta\|_{H^{1}}\|\nabla^{2} \theta\|_{H^{1}})\nonumber \\
&\lesssim(1+t)^{2}[(\|u\|_{L^{3}}+\|\nabla u\|_{L^{3}})(\|\nabla u\|_{L^{6}}+\|\nabla \theta\|_{L^{6}})+\|u\|_{L^{\infty}}(\|\nabla^{2} u\|_{L^{2}}+\|\nabla^{2} \theta\|_{L^{2}})](\|\nabla^{2} u\|_{H^{1}}+\|\nabla^{2} \theta\|_{H^{1}})\nonumber \\
&\lesssim(1+t)^{2}\|u\|_{H^{2}}(\|\nabla^{2} u\|_{H^{1}}^{2}+\|\nabla^{2} \theta\|_{H^{1}}^{2}).
\end{align}
Integrating (\ref{2.35}) from $0$ to $t$, we get
\begin{align}\label{2.35}
\int_{0}^{t}|J_{3}(\tau)|\,d\tau&\lesssim\sup_{0\leq \tau\leq t}\|u(\tau)\|_{H^{2}}\int_{0}^{t}(1+\tau)^{2}(\|\nabla^{2} u(\tau)\|_{H^{1}}^{2}+\|\nabla^{2} \theta(\tau)\|_{H^{1}}^{2})\,d\tau\nonumber\\
&\lesssim\mathcal{E}_{0}^{\frac{1}{2}}(t)\mathcal{E}_{s}(t)\lesssim\mathcal{E}_{0}^{\frac{3}{2}}(t)+\mathcal{E}_{s}^{\frac{3}{2}}(t).
\end{align}
Next, the estimate of $J_{4}$ is similar to that of $M_{4}$ in Lemma 3.3 of \cite{Zhu2018}, we have
\begin{align}\label{2.36}
\int_{0}^{t}|J_{4}(\tau)|\,d\tau&\lesssim\sup_{0\leq \tau\leq t}\|G(\tau)\|_{H^{2}}\int_{0}^{t}(1+\tau)^{2}\|\nabla^{2} u(\tau)\|_{H^{1}}\|\nabla\mathbb{P}\diver  G(\tau)\|_{L^{2}}\,d\tau\nonumber\\
&\lesssim\mathcal{E}_{0}^{\frac{1}{2}}(t)\mathcal{E}_{s}(t)\lesssim\mathcal{E}_{0}^{\frac{3}{2}}(t)+\mathcal{E}_{s}^{\frac{3}{2}}(t).
\end{align}
For $J_{5}$, it follows from integration by parts, H\"{o}lder's inequality and Sobolev's imbedding theorem, we get
\begin{align}\label{2.37}
J_{5}&\lesssim(1+t)^{2}[\|\mathbb{D}(u)\|_{L^{\infty}}\|\mathbb{D}(u)\|_{H^{1}}\|\nabla^{2} \theta\|_{H^{1}}+(\|Q\|_{L^{2}}+\|\nabla^{2}Q\|_{L^{2}})\|\nabla\mathbb{P}\diver  G\|_{L^{2}}]\nonumber \\
&\lesssim(1+t)^{2}[\|\nabla u\|_{H^{1}}\|\nabla^{2} u\|_{H^{1}}\|\nabla^{2} \theta\|_{H^{1}}+(\|\nabla u\|_{L^{\infty}}\|G\|_{L^{2}}+\|\nabla^{3}u\|_{L^{2}}\|G\|_{L^{\infty}}\nonumber \\
&\ \ \ \ +\|\nabla^{2}G\|_{L^{2}}\|\nabla u\|_{L^{\infty}})\|\nabla\mathbb{P}\diver  G\|_{L^{2}}]\nonumber \\
&\lesssim(1+t)^{2}(\|\nabla u\|_{H^{1}}\|\nabla^{2} u\|_{H^{1}}\|\nabla^{2} \theta\|_{H^{1}}+\|G\|_{H^{2}}\|\nabla^{2} u\|_{H^{1}}\|\nabla\mathbb{P}\diver  G\|_{L^{2}}).
\end{align}
Integrating (\ref{2.37}) from $0$ to $t$, we have
\begin{align}\label{2.38}
\int_{0}^{t}|J_{5}(\tau)|\,d\tau&\lesssim\sup_{0\leq \tau\leq t}\|\nabla u(\tau)\|_{H^{1}}\int_{0}^{t}(1+\tau)^{2}\|\nabla^{2} u(\tau)\|_{H^{1}}\|\nabla^{2} \theta(\tau)\|_{H^{1}}\,d\tau\nonumber\\
&\ \ \ \ +\sup_{0\leq \tau\leq t}\|G(\tau)\|_{H^{2}}\int_{0}^{t}(1+\tau)^{2}\|\nabla^{2} u(\tau)\|_{H^{1}}\|\nabla\mathbb{P}\diver  G(\tau)\|_{L^{2}}\,d\tau\nonumber\\
&\lesssim\mathcal{E}_{0}^{\frac{1}{2}}(t)\mathcal{E}_{s}(t)\lesssim\mathcal{E}_{0}^{\frac{3}{2}}(t)+\mathcal{E}_{s}^{\frac{3}{2}}(t).
\end{align}
Integrating (\ref{2.31}) with time, and combining the estimates of (\ref{2.32}), (\ref{2.33}), (\ref{2.35}), (\ref{2.36}) and (\ref{2.37}) together, we arrive at
\begin{align}\label{2.39}
\mathcal{E}_{s1}(t)&=\sup_{0\leq \tau\leq t}(1+\tau)^{2}(\|\nabla u(\tau)\|_{H^{1}}^{2}+\|\nabla \theta(\tau)\|_{H^{1}}^{2}+\|\mathbb{P}\diver  G(\tau)\|_{H^{1}}^{2})\nonumber \\
&\ \ \ \ +\int_{0}^{t}(1+\tau)^{2}(\|\nabla^{2} u(\tau)\|_{H^{1}}^{2}+\|\nabla^{2} \theta(\tau)\|_{H^{1}}^{2})\,d\tau\nonumber \\
&\lesssim\mathcal{E}_{s}(0)+\mathcal{E}_{0}(t)+\mathcal{E}_{s}(t)+\mathcal{E}_{0}^{\frac{3}{2}}(t)+\mathcal{E}_{s}^{\frac{3}{2}}(t).
\end{align}
\textbf{Step 2.} The estimate of $\mathcal{E}_{s2}(t)$.\\
Applying $\nabla\mathbb{P}$ on the first equation of system (\ref{2.5}), we get
\begin{equation}\label{2.40}
\nabla u_{t}-\nabla\Delta u+\nabla\mathbb{P}(u\cdot\nabla u)=\nabla\mathbb{P}(\diver  G),
\end{equation}
Taking the inner product of (\ref{2.40}) with $\nabla\mathbb{P}(\diver  G)$, and considering the time weight $(1+\tau)^{2}$, we have
\begin{equation}\label{2.41}
(1+\tau)^{2}\|\nabla\mathbb{P}(\diver  G)\|_{L^{2}}^{2}=J_{6}+J_{7}+J_{8},
\end{equation}
where
\begin{align*}
&J_{6}=-(1+\tau)^{2}\int_{\mathbb{R}^{3}}\nabla\Delta u:\nabla\mathbb{P}\diver  Gdx,\\
&J_{7}=(1+\tau)^{2}\int_{\mathbb{R}^{3}}\nabla\mathbb{P}(u\cdot\nabla u):\nabla\mathbb{P}\diver  G dx,\\
&J_{8}=(1+\tau)^{2}\int_{\mathbb{R}^{3}}\nabla u_{t}:\nabla\mathbb{P}\diver  G dx.
\end{align*}
Next, the estimates of $J_{6}-J_{8}$ are indeed similar to those for $M_{6}-M_{8}$ given in Lemma 3.2 of \cite{Zhu2018}, we have
\begin{align}\label{2.42}
\mathcal{E}_{s2}(t)&\lesssim\mathcal{E}_{s1}(t)+\mathcal{E}_{0}(0)+\mathcal{E}_{0}^{\frac{1}{2}}(t)\mathcal{E}_{s}^{\frac{1}{2}}(t)+\mathcal{E}_{0}^{\frac{1}{2}}(t)\mathcal{E}_{s}(t).
\end{align}
Finally, integrating (\ref{2.41}) with time, and combining the estimates of (\ref{2.39}) and (\ref{2.42}) together, we can conclude that
\begin{align}\label{2.43}
\mathcal{E}_{s}(t)&\lesssim\mathcal{E}_{s}(0)+\mathcal{E}_{0}(t)+\mathcal{E}_{s}(t)+\mathcal{E}_{0}^{\frac{3}{2}}(t)+\mathcal{E}_{s}^{\frac{3}{2}}(t).
\end{align}
Therefore, the proof of Lemma \ref{le2.4} is completed.
\end{proof}

\section{ Proof of Theorem 1.1 }\label{se3}
In this section, we first present the local well-posedness of the solution for the Cauchy problem \eqref{1.1}--\eqref{1.1'}, which can be obtained by the standard method in \cite{Chemin-Masmoudi2001}.

\begin{Proposition}
Assume that the initial data $(\Lambda^{-1}u_{0},\Lambda^{-1}\theta_{0})\in H^{3}(\mathbb{R}^{3})\times H^{3}(\mathbb{R}^{3}),  (\mathbb{F}_{0}-\mathbb{I})\in H^{2}(\mathbb{R}^{3})$, $\Lambda^{-1}G_{0}\in L^{2}(\mathbb{R}^{3})$. Then there exists a finite time $T_{1}>0$ such that the Cauchy problem \eqref{1.1}--\eqref{1.1'} admits a unique solution $(u, \tilde{\theta}, \mathbb{F})$ satisfying
\begin{align*}
\Big(\Lambda^{-1}u,\Lambda^{-1}(\tilde{\theta}-1),(\mathbb{F}-\mathbb{I})\Big)\in C\Big(0,T_{1};H^{3}\times H^{3}\times H^{2}\Big);
\Big(\Lambda^{-1}u_{t},\Lambda^{-1}\tilde{\theta}_{t},\mathbb{F}_{t}\Big)\in C\Big(0,T_{1};H^{2}\times H^{2}\times H^{1}\Big).
\end{align*}
\end{Proposition}

According to the global a priori estimates in section \ref{se2} and Proposition 3.1, we are now in a position to prove Theorem 1.1.
Within our proof framework, for the total energy $\mathcal{E}_{total}(t)=\mathcal{E}_{0}(t)+\mathcal{E}_{a}(t)+\mathcal{E}_{w}(t)+\mathcal{E}_{s}(t)$, making full use of the estimates of Lemma \ref{le2.2}, Lemma \ref{le2.3} and Lemma \ref{le2.4}, and employing Young's inequality and Lemma \ref{le5.1}, we can take some constant $C_{0}$ such that
\begin{equation}\label{3.1}
\mathcal{E}_{total}(t)\leq C_{0}\mathcal{E}_{total}(0)+C_{0}\mathcal{E}_{total}(t)+C_{0}\mathcal{E}_{total}^{\frac{3}{2}}(t).
\end{equation}

Applying the assumptions of initial data in Theorem \ref{th1.1}, we can choose the constant $\varepsilon>0$ to be sufficiently small so that
\begin{equation*}
C_{0}\mathcal{E}_{total}(0)\leq\frac{\varepsilon}{2}.
\end{equation*}
From the existence of local solution in Proposition \ref{3.1} and the standard energy method, there exists a time $T>0$ such that
\begin{equation}\label{3.2}
\mathcal{E}_{total}(t)\leq \varepsilon,\ \ \  \forall \ \ t\in[0,T].
\end{equation}
Let $T_{max}$ is the lifespan of solutions to the system (\ref{1.1})-(\ref{1.1'}) by
\begin{equation*}
T_{max}:=\sup\left\{t: \sup_{0\leq s\leq t}\mathcal{E}_{total}(s)\leq \varepsilon\right\}.
\end{equation*}
Combining the continuation argument and $\varepsilon$ is small enough, from (\ref{3.1}), we can conclude that $T_{max}=\infty$.
Therefore, the proof of Theorem 1.1 is completed.

\appendix
\renewcommand{\appendixname}{Appendix~\Alph{section}}

\section{Tools}\label{appendix}

In the appendix, we state some useful results that have been frequently used in the previous sections.

The following is the general Gagliardo-Nirenberg inequality:

\begin{Lemma}\label{le5.1}
Let $d=3, 1\leq q, r\leq \infty$ and $0\leq m\leq\alpha< l$, then we have
\begin{equation}\label{5.1}
\|\nabla^{\alpha}f\|_{L^p}\lesssim \|\nabla^{m}f\|_{L^q}^{1-\theta}\|\nabla^{l}f\|_{L^r}^{\theta},
\end{equation}
where $\frac{\alpha}{l}\leq\theta\leq1$ and $\alpha$ satisfies
\begin{equation*}
  \frac{\alpha}{3}-\frac1p=\left(\frac{m}{3}-\frac{1}{q}\right)(1-\theta)+\left(\frac{l}{3}-\frac{1}{r}\right)\theta.
\end{equation*}
Here, when $p=\infty$, we require that $0<\theta<1$.
\end{Lemma}

\begin{proof}
See Theorem (pp. 125--126) in \cite{Nirenberg1959}.
\end{proof}

In our arguments, we also need to use the following fractional Leibniz rule:
\begin{Lemma}\label{le5.2}
Let $s>0$, $n\geq2$, $1<p<\infty$, and $1\leq p_{1},q_{2}\leq\infty$. Then it holds that
\begin{equation*}
\|\,\Lambda^{s}(fg)\|_{L^{p}(\mathbb{R}^{n})}
\lesssim\|\,\Lambda^{s}f\|_{L^{p_{1}}(\mathbb{R}^{n})}
\|g\|_{L^{q_{1}}(\mathbb{R}^{n})}+\|f\|_{L^{p_{2}}(\mathbb{R}^{n})}
\|\,\Lambda^{s}g\|_{L^{q_{2}}(\mathbb{R}^{n})},
\end{equation*}
where
\begin{align*}
\frac{1}{p}=\frac{1}{p_{1}}+\frac{1}{q_{1}}=\frac{1}{p_{2}}+\frac{1}{q_{2}}.
\end{align*}
\end{Lemma}
\begin{proof}
The proof of this estimate can be consulted in \cite{Kato-Ponce1988}.
\end{proof}
Moreover, we can infer from the Hardy-Littlewood-Sobolev theorem that the following $L^p$-type inequality holds:
\begin{Lemma}\label{le5.3}
Let $d=3, 0\leq s<\frac{3}{2}, 1<p\leq2$ with $\frac{1}{2}+\frac{s}{3}=\frac{1}{p}$, it holds that
\begin{equation*}
\|f\|_{\dot{H}^{-s}}\lesssim\|f\|_{L^{p}}.
\end{equation*}
\end{Lemma}
\begin{proof}
See Theorem 1 (p. 119) in \cite{Stein1970}.
\end{proof}

\section*{Acknowledgements}

This work was partially supported by National Key R\&D Program of China (No. 2021YFA1002900).\\
C.F. Ai was partially supported by Yunnan Fundamental Research Projects (grant No. 202501AU070056).\\
Y. Wang was partially supported by Guangdong Provincial Key Laboratory of Applied Mathematics and Artificial Intelligence (No. 2026B1212020015).

\bigskip

{\bf Data Availability:} Data sharing is not applicable to this article.

\bigskip

{\bf Conflict of interest:} The authors declare that they have no conflict of interest.

\end{document}